\documentclass[11pt, reqno]{amsart}

\usepackage[a4paper,margin=1in]{geometry}
\usepackage{amsmath,amssymb,amsthm,mathtools}
\usepackage{microtype}
\usepackage{xcolor}
\usepackage{hyperref}
\usepackage[nameinlink,noabbrev]{cleveref}
\usepackage{lineno}
\newtheorem{theorem}{Theorem}
\newtheorem{lemma}[theorem]{Lemma}
\newtheorem{proposition}[theorem]{Proposition}

\theoremstyle{remark}

\newcommand{\Cay}{\operatorname{Cay}}
\newcommand{\val}{\operatorname{val}}
\newcommand{\logtwo}{\log_2}
\newcommand{\cU}{\mathcal{U}}
\newcommand{\cC}{\mathcal{C}}
\newcommand{\cH}{\mathcal{H}}
\newcommand{\cV}{\mathcal{V}}
\newcommand{\cD}{\mathcal{D}}

\title{Almost All Vertex-Transitive Graphs and Digraphs Are Hamiltonian}
\thanks{
Jie Han was partially supported by the National Natural Science Foundation of China (12371341) and by the Fundamental Research Funds for the Central Universities.
Hui Zhou was partially supported by a Start Fund of Hainan University (XJ2600000252).
}
\author{Jie Han}
\author{Jiale Yang}
\address{School of Mathematics and Statistics \\ Beijing Institute of Technology\\ Beijing\\ China}
\email{\{han.jie|jiale.yang\}@bit.edu.cn}
\author{Hui Zhou}
\address{School of Mathematics and Statistics, Key Laboratory of Engineering Modeling and Statistical Computation of Hainan Province, Hainan University, Haikou, 570228, P. R. China}
\email{zhouhlzu06@126.com}
\date{\today}

\begin{document}

\begin{abstract}
We prove that almost all isomorphism classes of finite vertex-transitive graphs are Hamiltonian. This is a counting analogue of Thomassen's conjecture. We also prove that almost all isomorphism classes of finite vertex-transitive digraphs contain a directed Hamilton cycle. 
\end{abstract}

\maketitle



\section{Introduction}

All graphs considered in this note are finite, simple, and undirected. A digraph is a finite loopless directed graph; opposite arcs are allowed. For a finite group $G$ and a subset $S\subseteq G\setminus\{1\}$, we write $\Cay(G,S)$ for the Cayley digraph with vertex set
$G$ and arcs $g\to gs$ for $g\in G$ and $s\in S$.
If $S=S^{-1}$, then every arc occurs together with
its reverse, and we regard $\Cay(G,S)$ as the
corresponding undirected Cayley graph, with edges
$\{g,gs\}$ for $g\in G$ and $s\in S$. A Hamilton path or cycle is a spanning path or cycle; in a digraph, a Hamilton cycle is directed.

Hamiltonicity in vertex-transitive graphs has been a central problem in graph theory. In 1969, Lov\'asz \cite{Lovasz} conjectured that every finite connected vertex-transitive graph has a Hamiltonian path. In 1978, Thomassen conjectured that all but finitely many connected vertex-transitive graphs have a Hamiltonian cycle (see \cite{Thomassen}). Both conjectures remain open; for background and recent progress, see \cite{GroenlandEtAl2025}. So far the best known general bound on the longest cycle is due to Ma and Zhao \cite{MaZhao2026} who proved that every connected vertex-transitive graph on $n\geq 3$ vertices contains a cycle of length at least $cn$, for an absolute constant $c>0$. Moreover, when the valency $d$ is sufficiently large, they obtain a cycle of length at least $(1-d^{-1/100})n$.
We omit the discussions on many interesting progress on this topic ~\cite{Babai1979,BedertEtAl2026,BucicEtAl2026Draft,BucicEtAl2026Sublinear,CHM2014,ChristophHunterSudakov2026,DeVos2023,GroenlandEtAl2025,LiMethuku2026NearlyLinear,MaZhao2025,NorinEtAl2026}.

The directed setting is different. Trotter and Erd\H{o}s \cite{TrotterErdos1978} showed that a connected vertex-transitive digraph need not contain a directed Hamilton cycle. Alspach \cite{Alspach1981} asked whether the \emph{perimeter gap}, the difference between the order of a digraph and the length of its longest directed cycle, can be arbitrarily large. Buci\'c, Hendrey, Mohar, Steiner and Yepremyan \cite{BucicEtAl2026} answered this affirmatively: for infinitely many $n$, there is a connected vertex-transitive digraph of order $n$ with perimeter gap at least $(1-o(1))\ln n$. Li and Methuku \cite{LiMethuku2026} strengthened this to a linear bound: for infinitely many $n$, there is a connected vertex-transitive digraph of order $n$ with perimeter gap at least $n/12$. Thus the direct analogue of Thomassen's conjecture is false for digraphs.

A recent theorem of Su and Xia \cite{SuXia2026} shows that almost all isomorphism classes of vertex-transitive graphs are Cayley graphs, confirming a longstanding conjecture of McKay and Praeger \cite{McP}. They also proved the corresponding result for vertex-transitive digraphs. These results provide a common starting point for studying Hamiltonicity in both settings.

\begin{theorem}\label{thm:main}
Almost all isomorphism classes of vertex-transitive graphs are Hamiltonian.
\end{theorem}

\begin{theorem}\label{thm:main-digraph}
Almost all isomorphism classes of vertex-transitive digraphs contain a directed Hamilton cycle.
\end{theorem}

Theorem~\ref{thm:main} is weaker than Thomassen's conjecture: it allows non-Hamiltonian connected vertex-transitive graphs to exist at arbitrarily large orders, provided that their proportion among the isomorphism classes of each order tends to zero. Similarly, Theorem~\ref{thm:main-digraph} is compatible with the non-Hamiltonian digraphs described above: their proportion among all vertex-transitive digraph classes of each order tends to zero.

The proofs follow a common strategy. We first use the results of Su and Xia to reduce to Cayley objects, and then show that the exceptional objects form a negligible proportion. In the undirected case, we show that almost all Cayley graphs are connected and have linear valency, and a result of Christofides, Hladk\'y and M\'ath\'e \cite{CHM2014} says such graphs are Hamiltonian. For the directed case, we consider the undirected Cayley graph $\Cay(G,S\cap S^{-1})$ associated with a Cayley
digraph $\Cay(G,S)$, and show that almost all such graphs are connected and have linear valency. The same theorem then yields a directed Hamilton cycle in the original digraph.

A related but different model is that of random Cayley graphs. Pak and Radoi\v{c}i\'c \cite{PaRa} conjectured that a uniformly random generating set of size $k\geq C\logtwo |G|$ gives a Hamiltonian Cayley graph with probability tending to one as $|G|\to\infty$. This conjecture was recently resolved by Dragani\'c, Montgomery, Munh\'a Correia, Pokrovskiy and Sudakov \cite{DMMPS}, using results on the Hamiltonicity of expanders. Our results instead concern the uniform counting measure on isomorphism classes of vertex-transitive graphs and digraphs.

\section{Tools}

A graph or digraph is vertex-transitive if its automorphism group acts transitively on its vertices. The valency $\val(\Gamma)$ of a vertex-transitive graph $\Gamma$ is the number of edges incident to any vertex. A digraph is called connected if its underlying undirected graph is connected.

For each positive integer $n$, let $\cU_n$ be the set of isomorphism classes of vertex-transitive graphs of order $n$, let $\cC_n\subseteq\cU_n$ be the set of Cayley graph classes, and let $\cH_n\subseteq\cU_n$ be the set of Hamiltonian classes. For digraphs, let $\cV_n$ be the set of isomorphism classes of vertex-transitive digraphs of order $n$, let $\cD_n\subseteq\cV_n$ be the set of Cayley digraph classes, and let $\cH_n^\to\subseteq\cV_n$ be the set of classes containing a directed Hamilton cycle. Thus Theorem~\ref{thm:main} is equivalent to $|\cH_n|/|\cU_n|\to 1$, while Theorem~\ref{thm:main-digraph} is equivalent to $|\cH_n^\to|/|\cV_n|\to 1$.

Our first reduction is due to Su and Xia: Cayley graph classes form a density-one subset of all vertex-transitive graph classes. 
A similar result is proved for digraphs.

\begin{theorem}[\cite{SuXia2026}, Theorem~1.1]\label{thm:suxia}
As $n\to\infty$,
\begin{equation}\label{eq:suxia}
\frac{|\cC_n|}{|\cU_n|}\geq 1-2^{-n/24+o(n)},
\qquad
\frac{|\cD_n|}{|\cV_n|}\geq 1-2^{-n/4+o(n)}.
\end{equation}
\end{theorem}

For the counting arguments, we also need lower bounds on the numbers of Cayley graph and digraph isomorphism classes. Su and Xia \cite{SuXia2026} provide both bounds in the following lemma.

\begin{lemma}[\cite{SuXia2026}, Lemma~6.3]\label{lem:suxia-lower}
For all sufficiently large $n$,
\begin{equation}\label{eq:suxia-lower}
|\cC_n|\geq 2^{\gamma(n)n-(\logtwo n)^2-2},
\qquad
|\cD_n|\geq 2^{n-(\logtwo n)^2-2},
\end{equation}
where
\[
\gamma(n)=
\begin{cases}
\frac12, & n\text{ is odd},\\[1mm]
\frac34, & n\text{ is even but not a power of }2,\\[1mm]
1, & n\text{ is a power of }2.
\end{cases}
\]
In particular, $|\cC_n|\geq 2^{n/2-o(n)}$ and $|\cD_n|\geq 2^{n-o(n)}$.
\end{lemma}

We will sum our representation counts over the isomorphism types of groups of order $n$. Let $g(n)$ denote the number of such types. For $n\geq 2$, write $n=p_1^{a_1} p_2^{a_2} \cdots p_k^{a_k}$ and put $\mu(n)=\max_i a_i\leq\logtwo n$. Pyber \cite{Pyber1993} proved that
$g(n)\leq n^{\frac{2}{27}\mu(n)^2+O(\mu(n)^{5/3})}.$ Consequently, as $n\to\infty$,
\begin{equation}\label{eq:group-subexp}
g(n)=2^{O((\logtwo n)^3)}=2^{o(n)}.
\end{equation}

Finally, we use the following theorem of Christofides, Hladk\'y and M\'ath\'e on Hamilton cycles in dense vertex-transitive graphs.

\begin{theorem}[\cite{CHM2014}, Theorem~2]\label{thm:chm}
For every $\alpha>0$ there exists $n_0=n_0(\alpha)$ such that every connected vertex-transitive graph on $n\geq n_0$ vertices and of valency at least $\alpha n$ contains a Hamilton cycle.
\end{theorem}

We will also use the following bounded-differences inequality of McDiarmid \cite{McDiarmid1989}.

\begin{lemma}[McDiarmid's inequality] \label{lem:mcdiarmid}
Let $X_1, X_2, \ldots,X_m$ be independent random variables, and let $f$ be a real-valued function of these variables. Suppose that there are constants $c_1, c_2, \ldots,c_m>0$ such that changing only the $i$-th coordinate of $f$ changes its value by at most $c_i$. Then, for every $t>0$,
\[
\mathbb{P}\bigl(f(X_1, X_2, \ldots,X_m)-\mathbb{E}f(X_1, X_2, \ldots,X_m)\leq -t\bigr)
\leq \exp\left(-\frac{2t^2}{\sum_{i=1}^m c_i^2}\right).
\]
\end{lemma}

\section{Counting exceptional Cayley objects}

For a Cayley graph $\Cay(G,S)$, with $S=S^{-1}$, we have 
\begin{equation}\label{eq:degree}
\val(\Cay(G,S))=|S|,
\qquad
\Cay(G,S)\text{ is connected}\iff\langle S\rangle=G.
\end{equation}

We use the following bound on the number of subgroups of a group of order $n$. Every subgroup can be generated by at most $\logtwo n$ elements: starting from the trivial subgroup, each new generator chosen outside the subgroup generated so far at least doubles its order. Hence the number of subgroups is at most
\begin{equation}\label{eq:subgroup-bound}
\sum_{j=0}^{\lfloor\logtwo n\rfloor}n^j 
\le n^{\logtwo n+1}
=2^{o(n)}.
\end{equation}

We first count the Cayley graph classes that are disconnected or have small valency.

\begin{proposition}\label{prop:bad-cayley}
We have 
\[
\bigl|\{\Gamma\in\cC_n:\Gamma\text{ is disconnected or }\val(\Gamma)<n/16\}\bigr|=o(|\cC_n|).
\]
\end{proposition}

\begin{proof}
Let $\cC_n^{\mathrm{low}}$ be the set of Cayley graph classes of valency less than $n/16$, and let $\cC_n^{\mathrm{disc}}$ be the set of disconnected Cayley graph classes.
We upper bound the number of such Cayley graph classes by the number of pairs $(G, S)$ for a group $G$ of order $n$ and an inverse-closed set $S\subseteq G\setminus\{1\}$.

First, for a fixed group $G$, we may drop the inverse-closed condition and count all subsets $S\subseteq G\setminus\{1\}$ with $|S|<n/16$. Choose $S$ uniformly at random, so that each element is independently included with probability $1/2$, and let $X=|S|$. Then $\mathbb EX=(n-1)/2$, and changing the membership of one element changes $X$ by at most $1$. By Lemma~\ref{lem:mcdiarmid}, we have
\[
\mathbb P(X<n/16)\leq\exp\left(-\frac{2((n-1)/2-n/16)^2}{n-1}\right)=\exp\left(-\frac{49}{128}n+O(1)\right).
\]
Since $1-\frac{49}{128\ln 2}<1/2$, using~\eqref{eq:group-subexp} and Lemma~\ref{lem:suxia-lower},
\[
|\cC_n^{\mathrm{low}}|
\leq g(n)2^{n-1}\mathbb P(X<n/16)
\leq 2^{(1-\frac{49}{128\ln 2})n+o(n)}
=o(|\cC_n|).
\]

Secondly, if $\Cay(G,S)$ is disconnected, then by \eqref{eq:degree} $S$ is contained in a proper subgroup $H<G$. By~\eqref{eq:subgroup-bound}, the number of choices for $H$ is at most $2^{o(n)}$. For each such $H$, there are at most $2^{|H|-1}$ choices for $S\subseteq H\setminus\{1\}$. If $n$ is odd, Lagrange's theorem gives $[G:H]\geq3$, so $|H|\leq n/3$; if $n$ is even, $[G:H]\geq2$, so $|H|\leq n/2$. It follows from~\eqref{eq:group-subexp} that
\[
\bigl|\cC_n^{\mathrm{disc}}\bigr|
\leq 
\begin{cases}
2^{n/3+o(n)}, & n\text{ is odd},\\
2^{n/2+o(n)}, & n\text{ is even}.
\end{cases}
\]
The lower bound in Lemma~\ref{lem:suxia-lower} now gives the required $o(|\cC_n|)$ estimate in both cases. Combining the two estimates proves the proposition.
\end{proof}

For a digraph $D$, let $D_{\mathrm{sym}}$ be the undirected graph on $V(D)$ in which $xy$ is an edge if and only if both $x\to y$ and $y\to x$ are arcs of $D$. In particular, if $D=\Cay(G,S)$, then, putting $T_S:=S\cap S^{-1}$, we have $D_{\mathrm{sym}} =\Cay(G,T_S)$. Since $T_S=T_S^{-1}$, this is an undirected Cayley graph. The graph $D_{\mathrm{sym}}$ is
determined by $D$ itself, independently of its Cayley representation.

\begin{proposition}\label{prop:bad-cayley-digraph}
We have
\[
\left|\left\{D\in\cD_n:
D_{\mathrm{sym}}\text{ is disconnected or }
\val(D_{\mathrm{sym}})<n/8
\right\}\right|
=o(|\cD_n|).
\]
\end{proposition}

\begin{proof}
Let $\cD_n^{\mathrm{low}}$ be the set of Cayley digraph classes $D$ with $\val(D_{\mathrm{sym}})<n/8$, and let $\cD_n^{\mathrm{disc}}$ be the set of classes $D$ for which $D_{\mathrm{sym}}$ is disconnected. As in the proof of Proposition~\ref{prop:bad-cayley}, we count Cayley representations $(G,S)$, where $G$ runs over one representative of each group isomorphism type of order $n$ and $S\subseteq G\setminus\{1\}$. Put $T=S\cap S^{-1}$.

First, fix a group $G$ and choose $S\subseteq G\setminus\{1\}$ uniformly at random. Let $X=|T|$. For each $g\neq 1$, the probability that $g\in T$ is $1/4$ if $g\neq g^{-1}$ and $1/2$ otherwise. Thus $\mathbb EX\geq(n-1)/4$.
Moreover, changing the membership of one element of $G\setminus\{1\}$ in $S$ changes $X$ by at most $2$. Hence, by Lemma~\ref{lem:mcdiarmid}, for $n\geq4$,
\[
\mathbb P(X<n/8)
\leq \exp\left(-\frac{2\left((n-1)/4-n/8\right)^2}{4(n-1)}\right)
=\exp\left(-\frac{n}{128}+O(1)\right).
\]
Summing over all group isomorphism types, by Lemma~\ref{lem:suxia-lower}, 
\[
|\cD_n^{\mathrm{low}}| \leq g(n)2^{n-1} e^{(-\frac{n}{128}+O(1))}=2^{n-\Omega(n)}=o(|\cD_n|).
\]

Secondly, suppose that $D_{\mathrm{sym}}$ is disconnected. For any representation $\Cay(G,S)$ of $D$, we have $\langle T\rangle\neq G$, so $T$ is contained in some proper subgroup $H<G$. Fix such an $H$ and write $h=|H|$.
There are at most $2^{h-1}$ choices for $S\cap(H\setminus\{1\})$. 
For elements in $G\setminus H$, let $G\setminus H = H_1\cup H_2$, where $H_1$ consists of the elements $g$ with $g=g^{-1}$ and $H_2$ consists of other elements.
Note that by the definition of $T$ and $T\subseteq H$, $H_1\cap S=\emptyset$ and each inverse pair in $H_2$ cannot be both included in $S$ as otherwise they are in $T$.
The latter implies that for each inverse pair there are three possibilities for their inclusion in $S$. 
Thus there are at most $2^{h-1}3^{(n-h)/2}$
choices for $S$. Since $h\leq n/2$, this is at most $2^{\eta n}$, where $\eta=\frac12+\frac14\logtwo 3<1$.
Again, by ~\eqref{eq:subgroup-bound}, ~\eqref{eq:group-subexp} and Lemma~\ref{lem:suxia-lower}, we have 
\[
|\cD_n^{\mathrm{disc}}|\leq g(n)2^{o(n)}2^{\eta n}=2^{\eta n+o(n)}=o(|\cD_n|).
\]

Combining the two estimates proves the proposition.
\end{proof}

\section{Proof of the main theorems}

\begin{proof}[Proof of Theorem~\ref{thm:main}]
Apply Theorem~\ref{thm:chm} with $\alpha=1/16$. Proposition~\ref{prop:bad-cayley} shows that all but $o(|\cC_n|)$ Cayley graph classes are connected and have valency at least $n/16$. Since every Cayley graph is vertex-transitive, Theorem~\ref{thm:chm} implies that all these graphs are Hamiltonian for sufficiently large $n$. Hence $|\cC_n\setminus\cH_n|=o(|\cC_n|)$. On the other hand, Theorem~\ref{thm:suxia} gives $|\cU_n\setminus\cC_n|=o(|\cU_n|)$. Therefore
\[
|\cU_n \setminus\cH_n|
\leq |\cU_n\setminus\cC_n|+|\cC_n\setminus\cH_n|
=o(|\cU_n|),
\]
which proves the theorem.
\end{proof}

\begin{proof}[Proof of Theorem~\ref{thm:main-digraph}]
By Proposition~\ref{prop:bad-cayley-digraph}, all but $o(|\cD_n|)$ Cayley digraph classes $D$ have $D_{\mathrm{sym}}$ connected and of valency at least $n/8$. Since $D_{\mathrm{sym}}$ is an undirected vertex-transitive graph, Theorem~\ref{thm:chm} with $\alpha=1/8$ implies that it contains a Hamilton cycle for sufficiently large $n$. As every edge of $D_{\mathrm{sym}}$ corresponds to a pair of opposite arcs in $D$, this gives a directed Hamilton cycle in $D$. Hence $|\cD_n\setminus\cH_n^\to|=o(|\cD_n|)$.
By Theorem~\ref{thm:suxia}, we also have $|\cV_n\setminus\cD_n|=o(|\cV_n|)$. Consequently,
\[
|\cV_n\setminus\cH_n^\to|
\leq |\cV_n\setminus\cD_n|+|\cD_n\setminus\cH_n^\to|
=o(|\cV_n|),
\]
which proves the theorem.
\end{proof}

\medskip
\noindent\textbf{Remark.}
From both proofs it is readily to see that the proportion of non-Hamiltonian (di)graphs is exponentially small, e.g., $|\cU_n \setminus\cH_n|
\leq 2^{-\varepsilon n} |\cU_n|$ and $|\cV_n\setminus\cH_n^\to|
\leq 2^{-\varepsilon n} |\cV_n|$, for some absolute $\varepsilon>0$.

\medskip
\noindent\textbf{Declaration of use of AI.}
The authors used ChatGPT 6 Astra for collecting the proof ideas, which reported a proof of Theorem \ref{thm:main} by showing i) all vertex-transitive graphs of order $n$ with valency at least $\log^{10^8} n$ are Hamiltonian, and ii) the number of non-Hamiltonian vertex-transitive graphs of smaller degree is exponentially smaller than the total number of vertex-transitive graph classes.
After Su and Xia's manuscript is available online, both parts only need to be done for Cayley graphs and the authors found the (short) proof without further help from AI.

\end{document}